\documentclass[11pt,a4paper]{article}

\usepackage[T1]{fontenc}
\usepackage{lmodern}
\usepackage{amsmath,amssymb,amsthm}
\usepackage{microtype}
\usepackage[margin=2.5cm]{geometry}
\usepackage[hidelinks]{hyperref}

\title{\vspace{-1.3cm}\textbf{ABC Gain Decompositions and the\\
       $k=3$ Erd\H{o}s--Woods Problem}}
\author{Ingo Alth\"ofer \and Karsten M\"uller}
\date{16 December 2026}
\hypersetup{
  pdftitle={ABC Gain Decompositions and the k = 3 Erd\H{o}s--Woods Problem},
  pdfauthor={Ingo Alth\"ofer and Karsten M\"uller},
  pdfsubject={Number theory, MSC 11A05, 11D75, 11J25},
  pdfkeywords={Erd\H{o}s--Woods problem, abc-quality, approximation gain,
               power gain, Mersenne numbers}
}

\newtheorem{theorem}{Theorem}[section]
\newtheorem{proposition}[theorem]{Proposition}
\newtheorem{corollary}[theorem]{Corollary}
\theoremstyle{remark}
\newtheorem{remark}[theorem]{Remark}

\DeclareMathOperator{\rad}{rad}
\DeclareMathOperator{\lcm}{lcm}
\DeclareMathOperator{\rrad}{rrad}
\DeclareMathOperator{\qu}{qu}
\DeclareMathOperator{\tow}{tow}
\begin{document}
\maketitle
\vspace{-1em}

\begin{abstract}
An Erd\H{o}s--Woods pair $1\le x<y$ of length three gives a triple
$1+y(y+2)=(y+1)^2$ of $abc$-quality $G_aG_p>2$.
Combining the real enhanced radicals of degrees $2$, $3$ and $5$,
we prove that the real approximation gain satisfies $G_a>7/8$.

For the classical length-two family, put $D=2^m-1$ and
$T_h=(1,D^h-1,D^h)$ for $m\ge2$ and $h\in\{2,4\}$.
We prove $G_a(T_2)>4/5$ for every $m$ and
$\liminf_{m\to\infty}G_a(T_4)\ge16/17$. The global minimum of
$G_a(T_4)$ is $\log(31^4)/\log(3\,578\,640)$, attained only at $m=5$.

The single limit $G_a(T_2)\to4/5$ is equivalent to
$\log\operatorname{rad}(2^n-1)\sim n\log 2$ as $n\to\infty$.
It is also equivalent to the convergence of the gain pairs for
$T_2$ and $T_4$ to $(4/5,5/4)$ and $(16/17,17/16)$, respectively,
together with eventual uniqueness of the minimizing degree $d=h$
in both families. The equivalences are unconditional. The $abc$
conjecture implies these limits.
\end{abstract}



\section{Introduction and gain decomposition}

Write $\rad(n)=\prod_{p\mid n}p$, with $\rad(1)=1$.
For $k\ge2$, positive integers $x<y$ form an \emph{Erd\H{o}s--Woods
pair of length $k$} if
\begin{equation}\label{eq:EW}
 \rad(x+i)=\rad(y+i)\qquad(0\le i<k).
\end{equation}
The Erd\H{o}s--Woods conjecture asks whether some fixed $k$ rules out
all such pairs \cite[Conjecture~2.2]{Waldschmidt}. Infinitely many pairs
exist for $k=2$. Finiteness for $k=3$ would imply the conjecture, and
nonexistence for $k=3$ would give the least possible $k$.

Waldschmidt \cite[pp.~255--256]{Waldschmidt} credits Langevin
\cite{Langevin92} with deducing the conjecture from $abc$.
Under $abc$, Langevin's radical estimate \cite[Theorem~2]{Langevin93}
applied to the shifts $0,1,2$ gives finiteness for $k=3$.
Langevin \cite[Theorem~1, $1^\circ$(i)]{Langevin96} also proves
finiteness under $abc$ for the weaker conditions
\begin{equation}\label{eq:weak}
 \rad(y+i)\mid x+i\qquad (i=0,1,2).
\end{equation}
Shorey and Tijdeman \cite[Theorem~9.1]{ShoreyTijdeman} exclude every
length-three pair under an explicit inequality of Baker.
We compare these hypotheses in Section~\ref{sec:abc}.

The triple $1+y(y+2)=(y+1)^2$ occurs in both parts of this paper.
For a length-three pair its quality exceeds two. We ask how much of
this quality must come from the approximation gain. For the classical
length-two family we compare the same triple with $1+y=y+1$.
The two approximation gains have different lower bounds, yet their
limiting behaviour is controlled by one radical asymptotic.

M\"uller and Taktikos \cite{MullerTaktikos} introduced approximation
and power gains for triples arising from convergents of surds.
We use de Weger's real gains \cite[Definitions~3 and~4]{deWeger},
extending the formulas to all coprime positive integer triples
$T=(A,B,C)$ with $A+B=C$ and $A<B$. Logarithms are natural unless a
base is indicated. For each integer $d\ge2$, write $B=\beta_d^d B'_d$
and $C=\gamma_d^d C'_d$, where $\beta_d^d$ and $\gamma_d^d$ are the
largest $d$th powers dividing $B$ and $C$, respectively.

The real enhanced radical of degree $d$, its minimum and the ordinary
radical are
\[
 R_d=\rrad_d(T)=A\beta_d B'_d\gamma_d C'_d,\qquad
 R=\min_{d\ge2}R_d,\qquad N=\rad(ABC).
\]
For $j\ge0$ put
\[
 f_d(j)=\lfloor j/d\rfloor+(j\bmod d)
       =j-(d-1)\lfloor j/d\rfloor,\qquad
 F_d(n)=\prod_{p^j\parallel n}p^{f_d(j)},
\]
where the product runs over $p\mid n$. As in
\cite[(7.1)]{LaniewskiMuller26}, prime factorization gives
\begin{equation}\label{eq:valuation}
 R_d=A F_d(BC)=A(BC)^{1/d}(B'_d C'_d)^{1-1/d}.
\end{equation}
The minimum exists since $R_d=ABC$ once $d$ exceeds all exponents
in $BC$. Every prime of $ABC$ divides each $R_d$, so $1<N\le R$.
The quality is the product of the real approximation gain $G_a$
and the real power gain $G_p$,
\begin{equation}\label{eq:gain_split}
 \qu=\frac{\log C}{\log N}=G_aG_p,\qquad
 G_a=\frac{\log C}{\log R},\qquad G_p=\frac{\log R}{\log N}.
\end{equation}
We write $R_d(T)$, $R(T)$, $N(T)$ and similarly for the gains when
the triple needs to be specified.

\section{Gain thresholds for length three}\label{sec:three}

\begin{theorem}\label{thm:EW3}
For every triple with $A=1$ we have
\begin{equation}\label{eq:general}
 G_a>\frac{7}{6+4/\qu}.
\end{equation}
In particular, if $1\le x<y$ satisfy \eqref{eq:weak}, the triple
\begin{equation}\label{eq:triple}
 T(y)=\bigl(1,y(y+2),(y+1)^2\bigr)
\end{equation}
satisfies
\[
 G_aG_p>2,\qquad \max(G_a,G_p)>\sqrt2,\qquad G_a>\frac78.
\]
If also $G_a\le3/2+\varepsilon$ for some $\varepsilon>0$, then
$G_p>4/(3+2\varepsilon)$.
\end{theorem}

\begin{proof}
We combine the degrees $2,3,5$. For $j\ge1$ the integer
\[
 t_j=j-\left\lfloor\frac j2\right\rfloor
      -\left\lfloor\frac j3\right\rfloor
      -\left\lfloor\frac j5\right\rfloor
 \le j-\frac{j-1}{2}-\frac{j-2}{3}-\frac{j-4}{5}
 =\frac{59-j}{30}<2
\]
is at most one. Hence
\[
 4f_2(j)+2f_3(j)+f_5(j)=3j+4t_j\le3j+4.
\]
Applying this at each $p^j\parallel BC$ and using $A=1$ gives
\begin{equation}\label{eq:weighted}
 R^7\le R_2^4 R_3^2 R_5\le(BC)^3N^4<C^6N^4.
\end{equation}
Taking logarithms and using \eqref{eq:gain_split} proves
\eqref{eq:general}.

For $T(y)$ we recall the argument in \cite[pp.~255--256]{Waldschmidt}.
Each $r_i=\rad(y+i)$ divides $y+i$ and, by \eqref{eq:weak}, also
$x+i$. Thus
\begin{equation}\label{eq:rad_bound}
 N=\rad\bigl(y(y+1)(y+2)\bigr)=\lcm(r_0,r_1,r_2)\mid y-x .
\end{equation}
It follows that $N\le y-x<y<\sqrt C$, whence $\qu>2$ and
$G_a>7/8$ by \eqref{eq:general}. The remaining assertions follow from
$G_aG_p>2$.
\end{proof}

For a fixed $y\ge2$ the one-sided conditions \eqref{eq:weak} are
equivalent to $N\mid y-x$. Thus a positive $x<y$ satisfying them
exists exactly when $N<y$, or equivalently $\qu(T(y))>2$.
Indeed $\qu(T(y))>2$ means $N<y+1$, and $N=y$ is impossible since
each prime divisor of $y+1$ divides $N$. The full condition
\eqref{eq:EW} also requires $\rad(x+i)\mid y+i$ for each shift.

\begin{remark}[The choice of degrees]\label{rem:weights}
The bound $7/8$ is optimal if one retains only the following constraints
on the exponents. Put $w_j=\sum_{p^j\parallel BC}\log p/\log C$ for $j\ge1$.
Then $\log R_d/\log C=\sum_j w_jf_d(j)$ for $A=1$. When $N<\sqrt C$
and $C$ is a square,
\[
 \sum_j w_j<\tfrac12,\qquad \sum_j j w_j<2,\qquad
 \sum_{2\mid j} j w_j\ge1.
\]
Allow any finitely supported nonnegative real weights satisfying these
inequalities. The proof of \eqref{eq:weighted} gives
$\min_{d\ge2}\sum_j w_j f_d(j)<8/7$. At the boundary, take
\[
 42(w_1,w_2,w_3,w_5,w_{14})=(2,7,5,5,2)
\]
with other weights zero. The first two sums are $1/2$ and $2$,
and the third is $1$. For $d=2,3,4,5$ the values of
$42\sum_j w_jf_d(j)$ are $48,48,51,48$, respectively.
For $d\ge6$ the first four weights alone contribute $56$ on this scale.
Decreasing $w_1$ by any $\eta\in(0,1/21)$ makes the first two
inequalities strict and gives minimum $8/7-\eta$.
This proves sharpness for the stated constraints only. It does not show
that such weights arise from consecutive integers.
\end{remark}

\begin{remark}\label{rem:hyp}
For a fixed presentation rule, Laniewski and M\"uller
\cite[\S5, (A) and (B)]{LaniewskiMuller26} consider the bounds
$G_a\le3/2+\varepsilon$ and $G_p\le3+\varepsilon$, each outside
a finite set depending on $\varepsilon$, for every $\varepsilon>0$.
See \cite[\S2.4]{deWeger} for numerical data.
For our minimizing rule, the first bound alone would force
$\liminf G_p\ge4/3$ along any sequence with $C\to\infty$ and $\qu>2$.
Multiplying the two bounds gives only $\limsup_{C\to\infty}\qu\le9/2$.
\end{remark}

\begin{proposition}\label{prop:aligned}
For $T(y)$ with arbitrary $y\ge2$ set $E_d=B'_d C'_d$.
If $E_d=y^{o(1)}$ along a sequence $y\to\infty$ for a fixed $d\ge2$,
then
\[
 R\le y^{4/d+o(1)},\qquad G_a\ge d/2-o(1).
\]
If $G_a\le K$ with $0<K<2$, then for every $d\ge4$,
\begin{equation}\label{eq:residual}
 E_d>C^{(d/K-2)/(d-1)}\ge C^{(4/K-2)/3}.
\end{equation}
\end{proposition}

\begin{proof}
By \eqref{eq:valuation}, $R^d\le R_d^d=BC\,E_d^{d-1}$.
The first assertion follows from $BC\sim y^4$ and $C\sim y^2$.
For the second, $R\ge C^{1/K}$ and $BC<C^2$ give
$E_d>C^{q_d}$ with $q_d=(d/K-2)/(d-1)$. Since $C=(y+1)^2$,
\[
 R\le R_2=F_2(B)(y+1)\le B(y+1)<C^{3/2}.
\]
Thus $K\ge G_a>2/3$, so $q_{d+1}-q_d=(2-1/K)/(d(d-1))>0$.
This proves \eqref{eq:residual}.
\end{proof}

Consequently, for any fixed $0<\varepsilon<1/2$, the bound
$G_a\le3/2+\varepsilon$ excludes $E_d=y^{o(1)}$ even for varying $d\ge4$.

\begin{remark}
For unrestricted $y$, the infimum of $G_a(T(y))$ is exactly $2/3$.
Indeed, for $y=4n+1$ the three consecutive integers are pairwise coprime
and none is divisible by $4$. Among $1\le n\le X$ the number for which
an odd square greater than one divides any of them is at most
\[
 3\sum_{\substack{3\le j\le\sqrt{4X+3}\\ j\ \text{odd}}}(X/j^2+1)
 \le \tfrac34 X+O(\sqrt X),
\]
since $(2k+1)^{-2}<1/(4k(k+1))$ for $k\ge1$. For the remaining $n$,
all three integers are squarefree. Hence $R=R_2=N=y(y+1)(y+2)$ and
$G_a\to2/3$ along this subsequence.
\end{remark}

\section{Pointwise bounds for the length-two family}\label{sec:two}

For each integer $m\ge2$ consider the classical pair
\cite[p.~256]{Waldschmidt}
\[
 x_m=2^m-2,\qquad y_m=2^m x_m .
\]
It satisfies \eqref{eq:EW} for $k=2$ since $x_m$ is even and
$y_m+1=(x_m+1)^2$. We study the direct triple and the triple
\eqref{eq:triple} at $y=y_m$,
\[
 T_2=(1,y_m,y_m+1),\qquad
 T_4=(1,y_m(y_m+2),(y_m+1)^2).
\]
In this section and the next put
\[
 P=2^m,\qquad D=P-1,\qquad U=P/2-1,\qquad V=PU+1 .
\]
The odd integers $U,D,V$ are pairwise coprime since $D=2U+1$,
$V=PU+1$ and $2V=D^2+1$. For $h\in\{2,4\}$ let $s=h/2$. Then
$T_h=(1,B_h,C_h)$ with
\begin{equation}\label{eq:factor}
 C_h=D^h,\qquad B_h=D^h-1=2^{m+s}W_h,\qquad
 W_2=U,\quad W_4=UV .
\end{equation}
In particular $W_h\asymp P^{h-1}$, and $2U=D-1$, $V<D^2$ give
\begin{equation}\label{eq:N}
 N_h:=N(T_h)=2\rad(W_h)\rad(D)\le2W_hD<C_h .
\end{equation}

\begin{theorem}\label{thm:elementary}
For every $m\ge2$ we have $G_a(T_2)>4/5$. For the associated triple,
\[
 \liminf_{m\to\infty}G_a(T_4)\ge\frac{16}{17},\qquad
 G_a(T_4)>\frac{16}{17}\quad\text{if }m\not\equiv1\pmod4.
\]
The minimum over all $m\ge2$ is attained only at $m=5$ and equals
\[
 \min_{m\ge2}G_a(T_4)
 =\frac{\log(31^4)}{\log(3\,578\,640)}
 \approx 0.9102385492 .
\]
\end{theorem}

\begin{proof}
From \eqref{eq:valuation} and \eqref{eq:factor},
\begin{equation}\label{eq:rradTh}
 R_d(T_h)=2^{f_d(m+s)} F_d(W_h)F_d(D^h).
\end{equation}
At $d=h$ the last factor is exactly $D$. Let $r$ be the least
nonnegative residue of $m+s$ modulo $h$. Then
$f_h(m+s)=(m+s)/h+r(1-1/h)$. Substituting
$W_h=(D^h-1)/2^{m+s}$ gives the comparison
\begin{equation}\label{eq:compare}
 \frac{R_h(T_h)}{C_h^{\,1+1/h^2}}=
 2^{(r-s)(1-1/h)}
 \left(\frac DP\right)^{1-1/h}(1-D^{-h})\,\frac{F_h(W_h)}{W_h}
 <2^{(r-s)(1-1/h)}.
\end{equation}
Indeed $F_h(W_h)\le W_h$ and $D<P$. When $r\le s$ this gives
$R(T_h)\le R_h(T_h)<C_h^{1+1/h^2}$, so $G_a(T_h)>h^2/(h^2+1)$.
For $h=2$ it covers every $m$. For $h=4$ the only remaining case is
$m\equiv1\pmod4$, where $r=3$ and
\begin{equation}\label{eq:exceptional}
 R(T_4)<2^{3/4}D^{17/4},\qquad
 G_a(T_4)>\frac{16}{17+3/\log_2 D}.
\end{equation}
This proves the assertion about the lower limit.

It remains to compare $m=5$ with the other indices. If
$m\equiv1\pmod4$ and $m\ge9$, then $\log_2 D>8$ and
\eqref{eq:exceptional} gives $G_a(T_4)>128/139>11/12$.
The other three residue classes already give $G_a(T_4)>16/17>11/12$.

At $m=5$ we have $B_4=2^7W_4$, $W_4=7215=3\cdot5\cdot13\cdot37$
and $C_4=31^4$. For $d\ne4$ we have $f_d(4)\ge2$, whence
\[
 R_d(T_4)\ge2W_4\cdot31^2
   >16W_4\cdot31=R_4(T_4)=3\,578\,640 .
\]
Thus $R(T_4)=3\,578\,640>(7/2)C_4$. Since $(7/2)^{11}>31^4=C_4$,
we obtain $R(T_4)^{11}>C_4^{12}$ and hence $G_a(T_4)<11/12$.
\end{proof}

\begin{remark}\label{rem:residue}
Both sides of $16/17$ occur even within the class $m\equiv1\pmod4$.
In this class \eqref{eq:compare} gives
\[
 \frac{R_4(T_4)}{C_4^{17/16}}
 =(2D/P)^{3/4}(1-D^{-4})\,F_4(W_4)/W_4.
\]
If $W_4$ is fourth-power-free, the last factor is one and this
expression exceeds one, since $2D/P\ge31/16$ and $D\ge31$.
It follows that $G_a(T_4)<16/17$ whenever $d=4$ minimizes in this case.
If $p^4\mid W_4$ for some prime $p$, then $F_4(W_4)/W_4\le p^{-3}\le1/27$,
so $G_a(T_4)>16/17$ regardless of the minimizing degree. This happens
for every $m=1+108j$, $j\ge1$, since $\varphi(81)=54$ and hence
$81\mid 2^{108j}-1=U$.
\end{remark}

For comparison, at $m=2,3,6$ the values of $R_4(T_4)$ are $30$, $2100$
and $15\,506\,820$, respectively. Each is less than $C_4$, so
$G_a(T_4)>1$ in all three cases.

\section{A single gain limit and the radical of a Mersenne number}
\label{sec:limits}

Write $M_n=2^n-1$ and define the logarithmic radical defect by
\[
 \Delta(a)=\log\frac{a}{\rad(a)}
          =\sum_{p^j\parallel a}(j-1)\log p .
\]
Thus $\Delta$ is additive on coprime products and
$\Delta(a)\le\Delta(b)$ whenever $a\mid b$. The condition
$\Delta(M_n)=o(n)$ concerns the contribution of repeated prime
factors of Mersenne numbers. For its relation to Wieferich primes
see Laniewski \cite[\S\S5--6]{Laniewski}.

\begin{theorem}\label{thm:limits}
Fix either $h=2$ or $h=4$. The following four assertions are equivalent.
\begin{enumerate}
 \item[\textup{(i)}] $G_a(T_2)\to4/5$ as $m\to\infty$.
 \item[\textup{(ii)}] $\log\rad(M_n)\sim n\log 2$ as $n\to\infty$.
 \item[\textup{(iii)}] $\log N_h\sim h\log P$ as $m\to\infty$.
 \item[\textup{(iv)}] As $m\to\infty$,
 \[
  \bigl(G_a(T_h),G_p(T_h)\bigr)
   \longrightarrow
     \left(\frac{h^2}{h^2+1},\frac{h^2+1}{h^2}\right).
 \]
\end{enumerate}
If any of these assertions holds, the unique minimizing degrees for
$T_2$ and $T_4$ are $2$ and $4$, respectively, for all sufficiently large $m$.
\end{theorem}

\begin{proof}
\emph{From the single gain to the Mersenne radical.}
Under \textup{(i)}, $\log_2 R(T_2)=5m/2+o(m)$. On the other hand,
\[
 R(T_2)\le R_2(T_2)=2^{\lceil(m+1)/2\rceil}F_2(U)D
 \le 2^{\lceil(m+1)/2\rceil}UD=2^{5m/2+O(1)} .
\]
The logarithms of the two outer terms differ by $o(m)$. Thus
$0\le\log(U/F_2(U))=o(m)$. The inequality
$j-1\le2\lfloor j/2\rfloor$ at each $p^j\parallel U$ gives
\[
 0\le \Delta(U)\le2\log(U/F_2(U))=o(m).
\]
Since $U=M_{m-1}$, this is \textup{(ii)}.

\emph{The two families have the same radical criterion.}
By \eqref{eq:N},
\[
 \log N_h=\log(2W_hD)-\Delta(W_h)-\Delta(D),\qquad
 \log(2W_hD)=h\log P+O(1).
\]
Thus \textup{(iii)} is equivalent to
$\Delta(W_h)+\Delta(D)=o(m)$. Since $D=M_m$ and both terms are
nonnegative, it implies \textup{(ii)}. Conversely, \textup{(ii)}
gives $\Delta(D)=o(m)$ and $\Delta(U)=o(m)$. For the extra factor
in $W_4$, observe that
\begin{equation}\label{eq:bridge}
 2V(P^2+2P+2)=(P^2-2P+2)(P^2+2P+2)
            =P^4+4=4(2^{4m-2}+1).
\end{equation}
As $V$ is odd, $V\mid 2^{4m-2}+1$, and hence $V\mid M_{8m-4}$.
It follows that $\Delta(V)\le\Delta(M_{8m-4})=o(m)$.
Since $\gcd(U,V)=1$, this proves \textup{(iii)} for both families.

\emph{Uniform comparison of the degrees.}
Assume \textup{(iii)}. The inequalities
$\rad(W_h)\le F_d(W_h)\le W_h$ imply
$\log_2 F_d(W_h)=(h-1)m+o(m)$ uniformly in $d$. For the other odd
factor we have the uniform bound
\begin{equation}\label{eq:error}
 \bigl|\log F_d(D^h)-f_d(h)\log D\bigr|\le 2h\Delta(D).
\end{equation}
Indeed, for $p^a\parallel D$ the coefficient of $\log p$ in the
difference vanishes if $a=1$. If $a\ge2$, then both $f_d(ha)$ and
$a f_d(h)$ lie in $[0,ha]$, so their difference in absolute value
is at most $ha\le2h(a-1)$. Now \eqref{eq:rradTh} gives
\begin{equation}\label{eq:uniform}
 \log_2 R_d(T_h)=f_d(m+h/2)+(h-1+f_d(h))m+o(m)
\end{equation}
uniformly over all integers $d\ge2$.

At $d=h$ the right-hand side is $(h+1/h)m+o(m)$.
If $d\ne h$, then $f_d(h)\ge2$ and $f_d(m+h/2)\ge0$. Hence
\[
 \inf_{\substack{d\ge2\\d\ne h}}
 \log_2\frac{R_d(T_h)}{R_h(T_h)}
 \ge (1-1/h)m-o(m)\longrightarrow+\infty .
\]
This proves eventual uniqueness even when the competing degree varies
with $m$. Since $\log_2 C_h\sim\log_2 N_h\sim hm$, we obtain
\textup{(iv)}. Conversely, the two limits in \textup{(iv)} multiply
to one, which implies \textup{(iii)} by \eqref{eq:gain_split}.
The equivalence of \textup{(ii)} and \textup{(iii)} for both choices
of $h$ now gives \textup{(iv)} for $h=2$ in particular, and hence
\textup{(i)}.
\end{proof}

Thus the single limit in \textup{(i)} is equivalent to the simultaneous
limits $(4/5,5/4)$ and $(16/17,17/16)$ together with eventual
uniqueness in both families. The larger gain in each limiting pair
is less than $\sqrt2$.

\begin{remark}[The next smallest enhanced radical]\label{rem:second}
For $T_4$, under the equivalent conditions of Theorem~\ref{thm:limits},
the coefficients of $m$ in \eqref{eq:uniform} for $d=4,3,2$ are
$17/4,16/3,11/2$, respectively, up to $o(1)$. For $d\ge5$ we have
$f_d(4)=4$, giving a uniform lower bound $7m-o(m)$ for $\log_2 R_d(T_4)$.
Thus $d=3$ eventually gives the second smallest value, with
\[
 \log_2\frac{R_3(T_4)}{R_4(T_4)}=\frac{13}{12}m+o(m).
\]
Fixing $d=2$ gives $\log C_4/\log R_2(T_4)\to8/11$.
Even without the radical condition, $F_2(D^4)=D^2$ and
\eqref{eq:rradTh} give $R_2(T_4)\ll P^{11/2}$, so the lower limit
of this last ratio is at least $8/11$.
\end{remark}

\section{Consequences of \texorpdfstring{$abc$}{abc} estimates}\label{sec:abc}

The preceding arguments are unconditional. We now distinguish the
estimates needed for the gain limits, for an effective bound on $y$,
and for exclusion of all length-three pairs.

\paragraph{The limiting gains.}
Assume that for each $\delta>0$ there is a constant $L_\delta$ such
that every coprime positive triple $A+B=C$ satisfies
\begin{equation}\label{eq:ordinary}
 C\le L_\delta N^{1+\delta},\qquad N=\rad(ABC).
\end{equation}
Applying this ordinary $abc$ estimate to $1+M_n=2^n$ gives
\[
 2^n\le L_\delta\bigl(2\rad(M_n)\bigr)^{1+\delta}.
\]
It follows that $\liminf_{n\to\infty}\log\rad(M_n)/(n\log 2)
\ge1/(1+\delta)$. Letting $\delta$ decrease to zero and using
$\rad(M_n)<2^n$ proves Theorem~\ref{thm:limits}\textup{(ii)}.
For a related bound on the powerful part of $a^n-1$, see Silverman
\cite[proof of Lemma~7]{Silverman}.

In particular, no effective value of $L_\delta$ is needed for either
gain limit. Also, \eqref{eq:ordinary} implies the two bounds in
Remark~\ref{rem:hyp} for the minimizing rule. Indeed $\limsup_{C\to\infty}
\qu\le1$ by the same logarithmic argument, while $G_a\le\qu$ and
$G_p<3\qu$ since $N\le R\le ABC<C^3$.

\paragraph{An effective cutoff.}
For a length-three pair, \eqref{eq:ordinary} with any fixed
$0<\delta<1$ gives $C<L_\delta C^{(1+\delta)/2}$ by
\eqref{eq:rad_bound}. This yields finiteness. To obtain an explicit
cutoff we consider a bound of the form
\begin{equation}\label{eq:abc}
 C\le\max\{K_1,N^2\}
\end{equation}
with an explicit constant $K_1\ge1$ independent of the triple.

\begin{corollary}\label{cor:finite}
Assume \eqref{eq:abc} for all coprime positive triples $A+B=C$.
Every pair $1\le x<y$ satisfying \eqref{eq:weak} then has
$(y+1)^2\le K_1$. In particular, there are no Erd\H{o}s--Woods
pairs of length $k$ whenever
\[
 k\ge3\qquad\text{and}\qquad \prod_{p\le k}p\ge\sqrt{K_1}.
\]
One may take $k=\max\{3,\lceil\log_2 K_1\rceil\}$.
\end{corollary}

\begin{proof}
For $T(y)$, \eqref{eq:rad_bound} gives $N^2<C=(y+1)^2$, so
\eqref{eq:abc} forces $C\le K_1$. For a pair of length $k\ge3$
and each prime $p\le k$, some $y+i$ with $0\le i<k$ is divisible
by $p$. Then $p\mid x+i$, so $p\mid y-x$. Thus
$\prod_{p\le k}p\le y-x<\sqrt{K_1}$.

For completeness, put $Q(n)=\prod_{p\le n}p$. We show that
$Q(n)\ge2^{n/2}$ for integers $n\ge3$. For $n\ge64$,
\[
 \frac{2^n}{n+1}\le\binom n{\lfloor n/2\rfloor}
 \le Q(n)(n/2)^{(\sqrt n+1)/2}.
\]
Indeed, by the factorial valuation formula each $p^j\le n$
contributes at most one to the exponent of $p$ in the binomial
coefficient. Only $p\le\sqrt n$ can contribute beyond the first
factor $p$, and the extra power is at most $n/p$. There are at most
$(\sqrt n+1)/2$ such primes. The inequality
\[
 \frac{\log_2(n+1)}n+
 \frac{\sqrt n+1}{2n}\log_2(n/2)<\frac12
\]
holds at $64$ and both terms decrease thereafter. For $3\le n<64$,
use monotonicity of $Q$ and the direct checks $Q(a)^2\ge2^b$ for
$(a,b)=(3,4),(5,6),(7,12),(13,28),(29,63)$.
\end{proof}

\paragraph{Excluding all pairs.}
The cutoff \eqref{eq:abc} allows exceptions at or below $K_1$.
Shorey and Tijdeman \cite[Theorem~9.1]{ShoreyTijdeman} exclude
all length-three pairs using Baker's explicit inequality
\cite[Conjecture~4]{Baker}. For the application it suffices to assume
\begin{equation}\label{eq:baker}
 C<\frac65 N\,\frac{(\log N)^w}{w!},\qquad w=\omega(N),\qquad N>2,
\end{equation}
where $\omega(N)$ counts the distinct prime divisors of $N$.
The restriction $N>2$ avoids $(1,1,2)$, for which the right-hand side
would be $(12/5)\log 2<2$. For $T(y)$ we always have $6\mid N$.

The proof in \cite[\S9]{ShoreyTijdeman} uses the consequence
$C<N^{7/4}$ of Laishram and Shorey \cite[Theorem~1]{LaishramShorey}.
Here $C<N^2$ suffices and follows directly. With $t=\log N$,
the terms of degrees $w-1,w,w+1$ in the exponential series give
\[
 N=e^t\ge\frac{t^w}{w!}\left(1+\frac wt+\frac t{w+1}\right)
 \ge(1+\sqrt2)\frac{t^w}{w!},
\]
since $2\sqrt{w/(w+1)}\ge\sqrt2$. Thus \eqref{eq:baker} contradicts
$N^2<C$ even under the one-sided conditions \eqref{eq:weak}.

\begin{remark}[Explicit constants]\label{rem:oai}
Theorem~A of the preprint \cite{ABC} states that, for every $\delta>0$,
\[
 C\le\max\{\tow_6(10^{15}(1+\lceil1/\delta\rceil)),\,N^{1+\delta}\},
 \qquad \tow_0(t)=t,\quad \tow_{j+1}(t)=2^{\tow_j(t)}.
\]
Taking this estimate as a hypothesis at $\delta=1$, Corollary~\ref{cor:finite}
gives $(y+1)^2\le\tow_6(2\cdot10^{15})$ and excludes all pairs of
length $\tow_5(2\cdot10^{15})$.

Sutherland \cite{Sutherland} reports checks of the Lean formalization
\texttt{EffectiveABC}. Its statement \texttt{log\_radical\_bound}
gives a smaller cutoff. At $\eta=1/3$ it reads
\[
 \log C\ge H\ \Longrightarrow\ \log N>\tfrac23\log C,\qquad
 H=2^{b^3},\quad b=2^{u^{50}},\quad u=2^{192000}.
\]
This implies \eqref{eq:abc} with $K_1=\exp H$ and forces
$(y+1)^2<\exp H$ in \eqref{eq:rad_bound}. Thus the length
$\lceil H/\log 2\rceil$ suffices under this hypothesis.
Neither explicit estimate enters Sections~\ref{sec:three}--\ref{sec:limits}.
\end{remark}

\section*{Acknowledgements}
The authors are grateful to Michel Waldschmidt for his encouragement
to write this short note and for helpful remarks on the literature.
OpenAI's ChatGPT assisted with auditing the manuscript, developing
the gain bounds and the equivalence in Theorem~\ref{thm:limits},
and revising the exposition.

\end{document}